\documentclass[11pt,reqno,letterpaper]{amsart}
\usepackage[T1]{fontenc}
\usepackage{mathtools}
\usepackage{newtxtext,newtxmath}
\usepackage[letterpaper,textwidth=6.24in,textheight=9.14in,headsep=16pt,headheight=14pt,footskip=21pt,centering]{geometry}
\usepackage{microtype,enumitem}
\usepackage[hidelinks]{hyperref}
\hypersetup{pdftitle={A simple theory without elimination of hyperimaginaries},pdfauthor={Artem Chernikov}}
\setlist[enumerate]{label=\textup{(\roman*)},leftmargin=2.1em,itemsep=2pt,topsep=4pt,parsep=0pt}
\allowdisplaybreaks[1]
\newtheorem{theorem}{Theorem}[section]
\newtheorem{lemma}[theorem]{Lemma}
\newtheorem{proposition}[theorem]{Proposition}
\newtheorem{fact}[theorem]{Fact}
\newtheorem{claim}{Claim}[theorem]
\DeclareMathOperator{\Autf}{Autf}
\DeclareMathOperator{\Gal}{Gal}
\DeclareMathOperator{\acl}{acl}
\newtheorem{mainthm}{Theorem}
\theoremstyle{definition}
\newtheorem{definition}[theorem]{Definition}
\newtheorem{remark}[theorem]{Remark}
\newcommand{\T}{\mathbb T}
\newcommand{\R}{\mathbb R}
\newcommand{\Z}{\mathbb Z}
\newcommand{\C}{\mathfrak C}
\newcommand{\K}{\mathcal K}
\newcommand{\cl}[1]{\langle #1\rangle}
\newcommand{\U}{T_{\forall}}
\DeclareMathOperator{\Aut}{Aut}
\DeclareMathOperator{\tp}{tp}
\DeclareMathOperator{\bdd}{bdd}
\newcommand{\ind}{\mathrel{\ooalign{%
  \hfil\raisebox{.1ex}{$\vert$}\hfil\cr
  \raisebox{-.7ex}{$\smile$}\cr}}}
\title[A simple theory without elimination of hyperimaginaries]{A simple theory without elimination of hyperimaginaries}
\author{Artem Chernikov}
\begin{document}
\begin{abstract}
There exists a simple $1$-based first-order theory with a bounded
$\varnothing$-type-definable equivalence relation on its home sort
such that no equivalence class is interdefinable with a sequence of
\mbox{ordinary imaginaries}.
\end{abstract}
\maketitle
\vspace{-\baselineskip}

\section*{Introduction}

For simple theories, introduced by Shelah \cite{Sh} as a generalization
of stable theories, Kim \cite{KimF} proved symmetry and transitivity of
forking and Kim and Pillay \cite{KP} established the independence
theorem over models.
Hart, Kim and Pillay \cite{HKP} introduced hyperimaginaries, classes
of possibly infinite tuples modulo type-definable equivalence relations, to construct
canonical bases in simple theories. By Lascar and Pillay \cite{LP},
a simple theory eliminates hyperimaginaries if canonical bases of
Lascar strong types are interdefinable with tuples of imaginaries.
Pillay and Poizat \cite{PP} proved elimination for stable theories.
Buechler, Pillay and Wagner \cite{BPW} extended it to supersimple
theories, leaving open the general case (see also \cite{CW}).
Palac\'in and Wagner \cite{PW} noted that the problem remained open even for
$1$-based simple theories. For background on simple theories and hyperimaginaries see the monographs \cite{Cas,KimBook,Wag}.

In a simple theory, elimination of bounded hyperimaginaries is equivalent
to the coincidence of strong and Lascar strong types over $\varnothing$
\cite{Cas}. Kim and Pillay \cite{KP} asked whether the independence
theorem holds over every algebraically closed set of imaginaries.
Kim \cite{Kim} showed that it holds over a set $A$ if and only if complete
types over $A$ determine Lascar strong types over $A$. For
$A=\acl^{\mathrm{eq}}(\varnothing)$ this amounts to asking whether strong
and Lascar strong types over $\varnothing$ coincide (see also \cite{CLPZ}).
Buechler \cite{B} and Shami \cite{S} proved that these notions
coincide in low simple theories. Chernikov, Kim and Ramsey \cite{CKR}
extended this result to low $\mathrm{NSOP}_1$ theories with existence.
Small theories eliminate finitary
hyperimaginaries \cite{Kim}. Elimination reduces to the finitary
case for bounded hyperimaginaries \cite{LP} and for
arbitrary hyperimaginaries in simple CM-trivial theories \cite{PW}.
Full elimination holds in small simple theories with finite coding
\cite{Wag} and in free amalgamation theories
\cite{Con}. The strict order property precludes elimination of
hyperimaginaries \cite{Adl}. Casanovas and Wagner \cite{CW}
constructed a nonsimple theory that lacks the strict order property
and does not eliminate hyperimaginaries.

Bouscaren, Lascar and Pillay realized every compact Lie group as the
Lascar group of a first-order theory. Ziegler \cite{Zie} extended this
result to all compact groups. Hrushovski \cite{Hru}
obtained the same result for simple Robinson theories.
Pourmahdian and Wagner \cite{PoW} separated strong types from Lascar
strong types in a simple positive Robinson theory. In continuous logic,
Hrushovski \cite{HruAx} observed that the Kim--Pillay group of a completion
of $\mathrm{ACFA}^{+}$ can have nontrivial identity component.
Ludwig \cite{Lud} proved simplicity of $\mathrm{ACFA}^{+}$ and computed
this component.

We show that even a simple $1$-based theory can fail to eliminate
bounded hyperimaginaries and that strong and Lascar strong types can
differ over~$\varnothing$.

\begin{mainthm}\label{thm:main}
There is a complete simple $1$-based first-order theory $T$ which
does not eliminate bounded hyperimaginaries. In a model of $T$ there
are two elements with the same strong type over $\varnothing$ but
distinct Lascar strong types over $\varnothing$.
\end{mainthm}

Write $\T\coloneqq\R/\Z$ additively. The proof builds on an idea of
Hrushovski \cite[proof of Proposition~4.1]{Hru} to construct a simple,
$1$-based first-order theory $T$ with
$\Gal_L(T)\cong\T$ as topological groups (Proposition~\ref{prop:group}).
In fact, the argument can be generalized to realize every compact group
as the Lascar group of a simple $1$-based theory, but for simplicity
of presentation we treat only the circle group here.

We encode the circle without naming an origin. In a monster model $\C$
of $T$ there is a surjection $t\colon\C\to\T$. The binary relations
in the language give finite-valued maps $U_n\colon\C^2\to\T$ converging
uniformly to $(a,b)\mapsto t(b)-t(a)$. Thus equality of coordinates in $\T$ is
$\varnothing$-type-definable. Every~automorphism preserves these differences
and hence acts on $\T$ by translation, and every translation occurs. Over
$\varnothing$, each Lascar strong type lies in one fiber of $t$, and
a single strong type meets them all.

We construct $T$ as the model completion of a universal theory
(Proposition~\ref{prop:mc}). As in Ben-Yaacov's criterion for Robinson
theories \cite[Theorem~2.24]{BY}, the key is to show that the projections
between quantifier-free type spaces are open.
If a finite diagram is realized over a tuple $a$, a finite part of the
quantifier-free type of $a$ must guarantee realizability in an extension.
These data may determine relative positions on the circle only approximately.
We impose explicit numeric bounds on the cumulative error in the $U_n$
along walks in a structure and use shortest paths in a finite graph
to adjust the witnesses simultaneously
(Lemmas~\ref{lem:potential} and~\ref{lem:extension}).
This is the technical core of the proof.
In order to establish the independence theorem over models
(and simplicity of $T$), we must amalgamate three
substructures with prescribed pairwise unions. We arrange that in any
walk violating a bound, each step after the first is given by a unary
function in the language. Thus any pairwise union containing the first two vertices
contains the whole walk (Proposition~\ref{prop:simple}).

\section{A universal theory}

We allow the empty structure
and the quantifier-free formulas $\top,\bot$. In an equality in $\T$,
a real number denotes its image modulo $\Z$.

\begin{definition}\label{def:language}
For $n<\omega$ put
\[
 q_0\coloneqq 1000,\qquad r_n\coloneqq (1+q_n)^{q_n+1},\qquad
 q_{n+1}\coloneqq r_nq_n .
\]
The language $L$ consists, for each $n<\omega$, of unary function
symbols $(f_{n,i}:i<q_n)$ and binary relation symbols
$(R_{n,i}:i<q_n)$. We call $n$ the \emph{level} of these symbols.
Let $T_0$ be the $L$-theory given by the universal axiom schema
expressing that in any $M\models T_0$, for each $n<\omega$ the
relations $(R_{n,i}^M:i<q_n)$ are pairwise disjoint with union $M^2$
(individual relations may be empty).

For $M\models T_0$ and $n<\omega$ define $U_n^M\colon M^2\to\T$ by
\[
 U_n^M(a,b)\coloneqq i/q_n,\qquad
 \text{where $i<q_n$ is the unique index with }M\models R_{n,i}(a,b).
\]
We call $U_n^M(a,b)$ the \emph{label} of $(a,b)$ at level $n$. For $a,b\in M$ put
\[
 F_n^M(a)\coloneqq\{a\}\cup\{f_{n,i}^M(a):i<q_n\},\qquad
 c_n^M(a,b)\coloneqq
 \begin{cases}
  6 &\text{if }b\in F_n^M(a),\\
  10 &\text{otherwise}.
 \end{cases}
\]
We omit the superscript $M$ when the structure is clear.

A \emph{walk} of length $\ell\ge1$ in a set $V$ is a sequence
$P=(a_0,\ldots,a_\ell)$ in $V$ with $a_i\ne a_{i+1}$ for $i<\ell$.
We allow repetitions at nonconsecutive positions. For $n<\omega$,
$s_n\colon V^2\to\R$ and distinct $a,b\in V$ write
\[
 e_n(a,b)\coloneqq s_n(a,b)-6,\qquad
 e_n(P)\coloneqq\sum_{i<\ell}e_n(a_i,a_{i+1}),\qquad
 \beta_{n,\ell}\coloneqq 4+\frac{\ell-1}{q_n}.
\]
\end{definition}

\begin{definition}\label{def:class}
Let $\K$ be the class of models $M$ of $T_0$ admitting maps
$t\colon M\to\T$ and $s_n\colon M^2\to[0,60]$ for $n<\omega$
with $s_n(a,a)=0$ for all $a\in M$ and satisfying the following
conditions. For every $n<\omega$ and $a,b\in M$ we require
\begin{align}
 U_n(a,b)&=t(b)-t(a)+s_n(a,b)/q_n \quad\text{in }\T,
                                                      \label{eq:colour}\\
 s_n(a,b)+s_n(b,a)&=60\quad(a\ne b),                   \label{eq:sum}\\
 s_n(a,b)&\ge c_n(a,b)+s_{n+1}(a,b)/r_n\quad(a\ne b). \label{eq:pair}
\end{align}
For every $n<\omega$ and every walk $P=(a_0,\ldots,a_\ell)$ in $M$
with $1\le\ell\le q_n$ and $a_1\notin F_n(a_0)$ we require
\begin{equation}\label{eq:walk}
 e_n(P)\ \ge\ \beta_{n,\ell}+s_{n+1}(a_0,a_\ell)/r_n .
\end{equation}
We call $t$ a \emph{phase map} on $M$ and $t(a)$ the \emph{phase}
of $a\in M$. We use $t^M,s_n^M,e_n^M$ when specifying the structure
is necessary.

For $n<\omega$, a set $V$, maps $t\colon V\to\T$, $s_n\colon V^2\to\R$ and
$a,b\in V$ we shall also consider the congruence
\begin{equation}\label{eq:grid}
 s_n(a,b)=q_n\bigl(t(a)-t(b)\bigr)\quad\text{in }\T.
\end{equation}
For distinct $a,b\in V$ a \emph{central choice} for $\{a,b\}$ at
level $n$ relative to $t$ consists of two values $s_n(a,b),s_n(b,a)\in[29,31]$
whose sum is $60$ and which satisfy the congruence~\eqref{eq:grid} for $(a,b)$ and $(b,a)$,
respectively.
\end{definition}

\begin{lemma}\label{lem:basic}\leavevmode
\begin{enumerate}[beginpenalty=10000]
\item\label{item:unique}
Let $t,(s_n)_{n<\omega}$ witness $M\in\K$. For all $a,b\in M$,
$t(b)-t(a)=\lim_{n\to\infty}U_n^M(a,b)$. If $t',(s'_n)_{n<\omega}$
also witness $M\in\K$, then $s'_n=s_n$ for every $n<\omega$ and
there is $u\in\T$ such that $t'(a)=t(a)+u$ for every $a\in M$.
Conversely, for every $u\in\T$ the translate $a\mapsto t(a)+u$
together with the same maps $(s_n)_{n<\omega}$ witnesses $M\in\K$.
\item\label{item:grid}
Given $n<\omega$, a set $V$ and maps $t\colon V\to\T$, $s_n\colon V^2\to[0,60]$,
the equation in Definition~\ref{def:class}\eqref{eq:colour} determines a unique family of relations
$(R_{n,i}:i<q_n)$ partitioning $V^2$ (allowing empty parts) if and only
if the congruence in Definition~\ref{def:class}\eqref{eq:grid} holds for all $a,b\in V$.
\item\label{item:central}
For every $t\colon V\to\T$, every two-element subset of $V$ and every
$n<\omega$, a central choice exists.
\item\label{item:reduce}
Let $M\models T_0$ and suppose $t\colon M\to\T$ and the maps
$s_n\colon M^2\to[0,60]$ satisfy Definition~\ref{def:class}\eqref{eq:colour}--\eqref{eq:pair}
for all $n<\omega$. In checking Definition~\ref{def:class}\eqref{eq:walk}
it then suffices to consider walks $P=(a_0,\ldots,a_\ell)$ in $M$
with pairwise distinct vertices such that
$a_{i+1}\in F_n(a_i)$ for $1\le i<\ell$ and
$s_n(a_i,a_{i+1})<29$ for $i<\ell$.
\end{enumerate}
\end{lemma}

\begin{proof}
\ref{item:unique} The limit follows from Definition~\ref{def:class}\eqref{eq:colour} since
$0\le s_n(a,b)/q_n\le60/q_n\to0$. If $t',(s'_n)_{n<\omega}$ also
witness $M\in\K$, then $t'(b)-t'(a)=t(b)-t(a)$ for all $a,b\in M$.
If $M\ne\varnothing$, fix $c\in M$ and put $u\coloneqq t'(c)-t(c)$.
Then $t'(a)=t(a)+u$ for every $a\in M$. If $M=\varnothing$, any
$u\in\T$ works. Subtracting the two expressions for $U_n^M(a,b)$ gives $s'_n(a,b)-s_n(a,b)\in q_n\Z\cap[-60,60]=\{0\}$.
Conversely, for any $u\in\T$ put $t'(a)\coloneqq t(a)+u$ for $a\in M$
and $s'_n\coloneqq s_n$ for $n<\omega$. Then
$t'(b)-t'(a)=t(b)-t(a)$ for all $a,b\in M$, so Definition~\ref{def:class}\eqref{eq:colour}
still holds. None of the other conditions involves $t$.

\ref{item:grid} Fix $a,b\in V$ and write
$t(b)-t(a)+s_n(a,b)/q_n=v+\Z$ with $0\le v<1$.
Assigning $(a,b)$ to $R_{n,i}$ satisfies Definition~\ref{def:class}\eqref{eq:colour}
if and only if $i=q_nv$. Since $0\le q_nv<q_n$, this determines
a unique relation containing $(a,b)$ precisely when $q_nv\in\Z$.
Equivalently, $q_n(t(b)-t(a))+s_n(a,b)=0$ in $\T$, which is
Definition~\ref{def:class}\eqref{eq:grid}.

\ref{item:central} The quotient map $\pi\colon\R\to\T$ maps $[29,31]$
onto $\T$, since each class $v+\Z$ with $0\le v<1$ contains $29+v$.
Choose $s_n(a,b)\in[29,31]$ with $\pi(s_n(a,b))=q_n(t(a)-t(b))$
and put $s_n(b,a)\coloneqq60-s_n(a,b)$. Then $s_n(b,a)\in[29,31]$ and
$\pi(s_n(b,a))=-\pi(s_n(a,b))=q_n(t(b)-t(a))$.

\ref{item:reduce}
Fix $n<\omega$ and distinct $a,b\in M$. By Definition~\ref{def:class}\eqref{eq:pair}
at $n+1$, $s_{n+1}(a,b)\ge c_{n+1}(a,b)\ge6$ since $s_{n+2}(a,b)\ge0$.
At $n$ this gives $e_n(a,b)\ge c_n(a,b)-6+6/r_n>0$.
If $b\notin F_n(a)$, then $c_n(a,b)=10$, so $e_n(a,b)>4$.
We use these observations freely in the rest of the proof.

Suppose a walk $P=(a_0,\ldots,a_\ell)$ in $M$ with $1\le\ell\le q_n$
and $a_1\notin F_n(a_0)$ violates Definition~\ref{def:class}\eqref{eq:walk}.
For $0\le j\le\ell$ put
$S_j\coloneqq\sum_{i<j}e_n(a_i,a_{i+1})=\sum_{i<j}(s_n(a_i,a_{i+1})-6)$.
By Definition~\ref{def:language}, $S_\ell=e_n(P)$ and
$\beta_{n,\ell}=4+(\ell-1)/q_n$. The failure of
Definition~\ref{def:class}\eqref{eq:walk} therefore gives
\[
 S_\ell=e_n(P)<\beta_{n,\ell}+\frac{s_{n+1}(a_0,a_\ell)}{r_n}
 \le 4+\frac{q_n-1}{q_n}+\frac{60}{r_n}<5,
\]
where we used $\ell\le q_n$, $s_{n+1}(a_0,a_\ell)\le60$ and $60/r_n<1/q_n$.
Each summand is positive, so the partial sums increase strictly.
Since $a_1\notin F_n(a_0)$, we have $S_1>4$.
Thus $S_1,\ldots,S_\ell$ all lie in the interval $(4,5)$.
For $1\le i<\ell$ it follows that $e_n(a_i,a_{i+1})=S_{i+1}-S_i<1$.
Hence $a_{i+1}\in F_n(a_i)$, since otherwise this difference would
exceed $4$. For every $i<\ell$, $e_n(a_i,a_{i+1})$ is one of the
positive summands of $e_n(P)$, so
$s_n(a_i,a_{i+1})=6+e_n(a_i,a_{i+1})\le 6+e_n(P)<11<29$.

Finally, by \ref{item:grid} the congruence in Definition~\ref{def:class}\eqref{eq:grid}
holds. Summing it over the first $j$ steps and using $6\in\Z$
gives $S_j=q_n(t(a_0)-t(a_j))$ in $\T$ for $0\le j\le\ell$.
If $a_i=a_j$ for some $i<j$, then $S_j-S_i\in\Z$.
This is impossible, since $S_0=0$ and $S_1,\ldots,S_\ell$ are
distinct elements of $(4,5)$. Thus the $a_i$'s are pairwise distinct.
Hence every walk violating Definition~\ref{def:class}\eqref{eq:walk}
satisfies all three restrictions in \ref{item:reduce}.
\end{proof}

\begin{lemma}\label{lem:universal}
$\K$ is the class of models of a universal $L$-theory $\U$
extending $T_0$. It has disjoint amalgamation over substructures,
including the empty substructure.
\end{lemma}
\begin{proof}
Let $\U$ consist of all universal $L$-sentences true in every member
of $\K$. Clearly $T_0\subseteq\U$. Fix $M\models\U$ and consider the
compact space $\Omega\coloneqq\T^M\times[0,60]^{\omega\times M^2}$
with the product topology. For each finite $D\subseteq M$ and $k<\omega$
let $C_{D,k}$ consist of the points $(t,(s_n)_{n<\omega})\in\Omega$
satisfying, for each $n\le k$, the equations $s_n(a,a)=0$ for $a\in D$
and all instances of Definition~\ref{def:class}\eqref{eq:colour}--\eqref{eq:walk} with
all vertices in $D$ and the indicated restrictions on the walks.
Each $C_{D,k}$ is a finite intersection of closed subsets of $\Omega$.
Indeed, for each instance of Definition~\ref{def:class}\eqref{eq:colour} we take the inverse image
of $\{U_n^M(a,b)\}$ under the continuous map
$(t,(s_j)_{j<\omega})\mapsto t(b)-t(a)+s_n(a,b)/q_n$ from $\Omega$ to $\T$.
For each remaining condition the left side minus the right side is a
continuous real-valued function on $\Omega$. We take the inverse image
of $\{0\}$ for an equation and of $[0,\infty)$ for an inequality.
By Definition~\ref{def:class}, $M\in\K$ if and only if
$\bigcap_{D,k}C_{D,k}\ne\varnothing$. For any finite nonempty family
$(C_{D_i,k_i}:i<\ell)$ we have
$C_{D,k}\subseteq\bigcap_{i<\ell}C_{D_i,k_i}$, where
$D\coloneqq\bigcup_{i<\ell}D_i$ and $k\coloneqq\max_{i<\ell}k_i$.
Thus by compactness of $\Omega$ it suffices to show that each
$C_{D,k}$ is nonempty.

Fix a finite $D\subseteq M$ and $k<\omega$. In variables $(y_d:d\in D)$
form a quantifier-free formula $\delta$ asserting that the $y_d$ are
pairwise distinct and recording the following for $a,b\in D$ and $n\le k$.
Include $R_{n,i}(y_a,y_b)$ for the unique $i<q_n$ with
$M\models R_{n,i}(a,b)$. Also include
$y_b=y_a\lor\bigvee_{i<q_n}y_b=f_{n,i}(y_a)$ if $b\in F_n^M(a)$,
and its negation otherwise.
Some $N\in\K$ realizes $\delta$, since otherwise the universal
closure of $\neg\delta$ belongs to $\U$, contrary to $M\models\delta((d)_{d\in D})$.
Thus there is an injection $h\colon D\to N$ such that for all
$a,b\in D$ and $n\le k$ we have
$U_n^N(h(a),h(b))=U_n^M(a,b)$ and
$(h(b)\in F_n^N(h(a))\iff b\in F_n^M(a))$.
In particular, $c_n^N(h(a),h(b))=c_n^M(a,b)$.
Choose maps $t^N,s_n^N$ witnessing $N\in\K$. On $D$ put
$t(a)\coloneqq t^N(h(a))$ and on $D^2$ put
$s_n(a,b)\coloneqq s_n^N(h(a),h(b))$ for $n\le k+1$.
We need $s_{k+1}^N$ for Definition~\ref{def:class}\eqref{eq:pair} and \eqref{eq:walk} at $n=k$.
Choose $t(a)\in\T$ arbitrarily for $a\in M\setminus D$.
For $n<\omega$ and $(a,b)\in M^2$, choose $s_n(a,b)\in[0,60]$
arbitrarily whenever $(a,b)\notin D^2$ or $n>k+1$.
By the properties of $h$,
each condition defining $C_{D,k}$ holds because the corresponding
condition on the images of the elements of $D$ holds in $N$.
Thus $C_{D,k}\ne\varnothing$, as required.

For amalgamation, take $M_1,M_2\in\K$ with a common substructure
$M_0$, replacing them by copies with $M_1\cap M_2=M_0$.
For $i=1,2$ choose maps $t^i,s_n^i$ witnessing $M_i\in\K$.
Their restrictions to $M_0$ satisfy Definition~\ref{def:class}\eqref{eq:colour} for the same
$U_n^{M_0}$. By Lemma~\ref{lem:basic}\ref{item:unique},
$s_n^1$ and $s_n^2$ agree on $M_0^2$ for every $n$, and after
translating $t^2$ we may assume $t^1$ and $t^2$ agree on $M_0$.

\enlargethispage{3pt}
Put $M\coloneqq M_1\cup M_2$ and $t\coloneqq t^1\cup t^2$.
For each $n<\omega$ put $f_{n,j}^M\coloneqq f_{n,j}^{M_1}\cup f_{n,j}^{M_2}$
for $j<q_n$ and define $s_n\colon M^2\to[0,60]$ as follows.
If $a,b\in M_i$ for some $i\in\{1,2\}$, put $s_n(a,b)\coloneqq s_n^i(a,b)$.
This is well defined by the agreement on $M_0^2$.
For each $a\in M_1\setminus M_0$ and $b\in M_2\setminus M_0$,
use Lemma~\ref{lem:basic}\ref{item:central} to make a central choice
of $s_n(a,b),s_n(b,a)$ at level $n$ relative to $t$.

For such $a,b$ the central choice gives $s_n(a,b)=q_n(t(a)-t(b))$
in $\T$ and $s_n(b,a)=60-s_n(a,b)$ in $\R$. Since $60\in\Z$,
we also have $s_n(b,a)=-s_n(a,b)=q_n(t(b)-t(a))$ in $\T$.
Thus Definition~\ref{def:class}\eqref{eq:grid} holds for both
$(a,b)$ and $(b,a)$. On each $M_i^2$ it holds by
Lemma~\ref{lem:basic}\ref{item:grid}. Hence for every $(a,b)\in M^2$
there is a unique $j<q_n$ such that
$t(b)-t(a)+s_n(a,b)/q_n=j/q_n$ in $\T$, again by
Lemma~\ref{lem:basic}\ref{item:grid}. Put $(a,b)$ in $R_{n,j}^M$ for
this $j$ alone. Then $M\models T_0$ and Definition~\ref{def:class}\eqref{eq:colour}
holds. On $M_i^2$ the same equation holds in $M_i$, so uniqueness of $j$
shows that $M_i$ is a substructure of $M$.

For distinct $a,b\in M_i$, Definition~\ref{def:class}\eqref{eq:sum}
holds since $s_n$ agrees with $s_n^i$ on $M_i^2$.
Moreover, $F_n^M(a)=F_n^{M_i}(a)$, so $c_n^M(a,b)=c_n^{M_i}(a,b)$.
As $s_{n+1}$ also agrees with $s_{n+1}^i$ on $M_i^2$,
Definition~\ref{def:class}\eqref{eq:pair} follows from the same
inequality in $M_i$. On the remaining pairs, by the central choice,
$s_n(a,b)+s_n(b,a)=60$ and
$s_n(a,b)\ge29>10+60/r_n\ge c_n^M(a,b)+s_{n+1}(a,b)/r_n$.

To verify Definition~\ref{def:class}\eqref{eq:walk}, fix $n<\omega$
and a walk $P=(a_0,\ldots,a_\ell)$ in $M$ with $1\le\ell\le q_n$
and $a_1\notin F_n^M(a_0)$. By Lemma~\ref{lem:basic}\ref{item:reduce}
we may assume that $s_n(a_0,a_1)<29$ and
$a_{j+1}\in F_n^M(a_j)$ for $1\le j<\ell$.
If no $M_i$ contained both $a_0$ and $a_1$, one would belong to
$M_1\setminus M_0$ and the other to $M_2\setminus M_0$.
Our central choice would then give $s_n(a_0,a_1)\in[29,31]$, a contradiction.
Fix $i\in\{1,2\}$ with $a_0,a_1\in M_i$. For $1\le j<\ell$,
if $a_j\in M_i$, then $a_{j+1}\in F_n^M(a_j)=F_n^{M_i}(a_j)\subseteq M_i$.
Thus $P$ lies in $M_i$ and $a_1\notin F_n^{M_i}(a_0)$.
Definition~\ref{def:class}\eqref{eq:walk} therefore holds for $P$ in $M_i$,
and both sides of the inequality have the same values in $M$ as in $M_i$.
This proves $M\in\K$ and gives the required disjoint amalgam.
\end{proof}

\section{Extension of finite diagrams}

\begin{fact}[{\cite[Theorem~24.9]{CLRS}}]\label{fact:difference}
Let $G$ be a finite digraph on $V$ with real edge weights, allowing
parallel edges. The weight of a path or cycle is the sum of the
weights of its edges. There exist real numbers $(g_i:i\in V)$ such that
$g_j-g_i\le w$ for every edge $i\to j$ of weight $w$ if and only if
every~simple~directed~cycle
(i.e., one in which only the first and last vertices coincide)
has nonnegative weight. In this case, adjoin to $G$ a vertex
$s\notin V$ and an edge $s\to i$ of weight zero for each $i\in V$.
For each $i\in V$ one may take $g_i$ to be the minimum weight of a
simple directed path from $s$ to $i$ in the resulting graph.
\end{fact}

\begin{lemma}\label{lem:potential}
Let $M\in\K$, let $D,X\subseteq M$ be disjoint finite sets and put
$V\coloneqq D\cup X$. Let $m<\omega$ satisfy $q_m>2|V|$ and $F_m^M(d)\cap X=\varnothing$
for all $d\in D$. Given real numbers $h_d$ with $|h_d|\le60/r_m$ for all $d\in D$,
there are real numbers $h_x$ with $|h_x|\le1/4$ for all $x\in X$ such that
\begin{align}
 e_m(x,j)+h_x-h_j&\ge60/r_m
     &&(x\in X,\ j\in V\setminus\{x\}),\label{eq:out}\\
 e_m(P)+h_d-h_{x_\ell}&\ge\beta_{m,\ell}+60/r_m
     &&(P=(d,x_1,\ldots,x_\ell)),\label{eq:in}
\end{align}
where in \eqref{eq:in} $d\in D$, $\ell\ge1$ and $x_1,\ldots,x_\ell$
are pairwise distinct elements of $X$.
\end{lemma}
\begin{proof}
Put $q\coloneqq q_m$ and $\varepsilon\coloneqq 1/(4q)$. Take a vertex
$*\notin V$ and let $\pi\colon V\to X\cup\{*\}$ fix $X$ and send $D$
to $*$. On the vertex set $X\cup\{*\}$, form the following weighted
digraph, allowing parallel edges.
\begin{enumerate}
\item For each pair $(x,j)$ in \eqref{eq:out} put an edge $x\to\pi(j)$ of weight
$e_m(x,j)-\varepsilon$.
\item For each walk $P$ in \eqref{eq:in} put an edge $*\to x_\ell$ of weight
$e_m(P)-\beta_{m,\ell}-\varepsilon$.
\end{enumerate}
All weights are at least $-\varepsilon$ by
Definition~\ref{def:class}\eqref{eq:pair} and \eqref{eq:walk}
(in (i), $e_m(x,j)\ge s_{m+1}(x,j)/r_m\ge6/r_m>0$ by applying
Definition~\ref{def:class}\eqref{eq:pair} at $m$ and $m+1$, and in
(ii), $e_m(P)\ge\beta_{m,\ell}$ since $\ell\le |X|<q$ and
$F_m^M(d)\cap X=\varnothing$).

Let $C=(y_0,\ldots,y_k)$ be a simple directed cycle in $X$, with
$y_k=y_0$. All edges of $C$ are of type (i), so by the preceding bound
$e_m(C)=\sum_{i<k}e_m(y_i,y_{i+1})\ge 6k/r_m>0$.
Since $6\in\Z$, summing Definition~\ref{def:class}\eqref{eq:grid}
along $C$ gives $e_m(C)=q\sum_{i<k}(t(y_i)-t(y_{i+1}))
=q(t(y_0)-t(y_k))=0$ in $\T$. Thus $e_m(C)$ is a positive integer.
Since $k\le |X|$, the weight of $C$ is
$e_m(C)-k\varepsilon\ge 1-|X|\varepsilon>0$.

Now let $C=(*,y_1,\ldots,y_p,*)$ be a simple directed cycle through
$*$, where $1\le p\le |X|$ and $y_1,\ldots,y_p$ are distinct elements
of $X$. Its first edge is of type (ii), given by a walk
$P=(d,x_1,\ldots,x_\ell)$ as in \eqref{eq:in} with $x_\ell=y_1$.
The other $p$ edges are of type (i), since they start in $X$.
The last edge comes from a pair $(y_p,d')$ with $d'\in D$,
since $\pi^{-1}(*)=D$. Appending these $p$ steps to $P$ gives the walk
$Q\coloneqq(d,x_1,\ldots,x_{\ell-1},y_1,\ldots,y_p,d')$ in $M$.
Since $x_1\notin F_m^M(d)$ and $\ell+p\le2|X|<q$,
Definition~\ref{def:class}\eqref{eq:walk} gives $e_m(Q)\ge\beta_{m,\ell+p}$
even if $Q$ has repeated vertices. The weight of $C$ is therefore
\[
 e_m(Q)-\beta_{m,\ell}-(p+1)\varepsilon
 \ge \beta_{m,\ell+p}-\beta_{m,\ell}-(p+1)\varepsilon
 =\frac{p}{q}-\frac{p+1}{4q}>0.
\]

For $i\in X\cup\{*\}$ let $g_i$ be the minimum weight of a simple
directed path from the new vertex $s$ to $i$ as in Fact~\ref{fact:difference}.
Then $g_j-g_i\le w$ for every edge $i\to j$ of weight $w$.
The single edge $s\to i$ is a simple path of weight zero, so the
minimum $g_i$ is at most zero. Choose a simple path
$s\to y_0\to\cdots\to y_k=i$ attaining this minimum.
The $k+1$ vertices $y_0,\ldots,y_k$ are distinct elements of
$X\cup\{*\}$, so $k\le |X|$. The first edge has weight zero and
each of the remaining $k$ edges has weight at least $-\varepsilon$.
Thus $g_i\ge-k\varepsilon\ge-|X|\varepsilon$.

Put $h_x\coloneqq g_x-g_*$ for $x\in X$. Since $g_x,g_*\in[-|X|\varepsilon,0]$,
we have $|h_x|\le |X|\varepsilon<1/4$. Since $q\ge1000$,
$r_m=(1+q)^{q+1}>480q$. Thus $\varepsilon=1/(4q)>120/r_m$,
so $\varepsilon-60/r_m>60/r_m$.

For $(x,j)$ as in \eqref{eq:out}, the edge in (i) gives
$e_m(x,j)+g_x-g_{\pi(j)}\ge\varepsilon$.
If $j\in X$, then $g_x-g_{\pi(j)}=h_x-h_j$, so
$e_m(x,j)+h_x-h_j\ge\varepsilon$.
If $j\in D$, then $\pi(j)=*$, so $e_m(x,j)+h_x\ge\varepsilon$.
The hypothesis of the lemma on $(h_d:d\in D)$ gives
$h_j\le |h_j|\le60/r_m$. Hence
$e_m(x,j)+h_x-h_j\ge\varepsilon-h_j\ge\varepsilon-60/r_m>60/r_m$.
Thus \eqref{eq:out} holds in both cases.

For $P=(d,x_1,\ldots,x_\ell)$ as in \eqref{eq:in}, the edge in (ii)
gives $h_{x_\ell}=g_{x_\ell}-g_*\le e_m(P)-\beta_{m,\ell}-\varepsilon$.
Since $h_d\ge-60/r_m$, this yields
$e_m(P)+h_d-h_{x_\ell}\ge\beta_{m,\ell}+\varepsilon-60/r_m
>\beta_{m,\ell}+60/r_m$, proving \eqref{eq:in}.
\end{proof}

\begin{lemma}\label{lem:extension}
Let $\varphi(u,v)$ be a quantifier-free $L$-formula, $M\in\K$,
$a\in M^{|u|}$ and $b\in M^{|v|}$ with $M\models\varphi(a,b)$.
There is a quantifier-free
$L$-formula $\theta(u)$ with $M\models\theta(a)$ such that whenever
$B\in\K$ and $B\models\theta(a')$, some extension $N\in\K$ of $B$
satisfies $\exists v\,\varphi(a',v)$.
\end{lemma}
\begin{proof}
Let $A\coloneqq\cl a$ be the substructure of $M$ generated by $a$.
Let $O\subseteq M$ consist of the entries of the tuples $a$ and $b$
and the values of all subterms of $\varphi$ at $(a,b)$.
Put $X\coloneqq O\setminus A$ and
$D_0\coloneqq O\cap A$.

\medskip
\noindent\emph{The choice of the formula $\theta(u)$.}
For $n<\omega$ let $D_{n+1}$ consist of the points reached from $D_n$
by at most $q_n$ steps $i\mapsto j$ with $j\in F_n^M(i)$. Then
$D_n\subseteq D_{n+1}\subseteq A$ and
$|D_{n+1}|\le(1+q_n)^{q_n}|D_n|$. For $m<\omega$ let $L_{<m}$
be the sublanguage of $L$ consisting of the symbols of levels $n<m$.
Since
\[
 \frac{q_m}{\prod_{n<m}(1+q_n)^{q_n}}
   =1000\prod_{n<m}(1+q_n)\longrightarrow\infty,
\]
we may choose $m<\omega$ such that $\varphi$ is an $L_{<m}$-formula and
$q_m>2(|D_m|+|X|)$. Put $V_n\coloneqq D_n\cup X$ for $n\le m+1$.

For each $d\in D_{m+1}$ choose a term $\tau_d(u)$ with $\tau_d(a)=d$.
Let $\theta(u)$ be the conjunction of the literals true of $a$ whose
underlying atomic formulas have one of the forms
\[
 \tau_d=\tau_e,\quad u_j=\tau_d,\quad f_{n,i}(\tau_d)=\tau_e,\quad
 R_{n,i}(\tau_d,\tau_e)
 \quad(d,e\in D_{m+1},\ j<|u|,\ n\le m+1,\ i<q_n).
\]
Let $B\in\K$ and $a'\in B^{|u|}$ be such that $B\models\theta(a')$.

\begin{claim}\label{clm:theta}
After replacing $(B,a')$ by an isomorphic copy, the following hold.
\begin{enumerate}[beginpenalty=10000]
\item\label{item:theta-copy}
$a'=a$, $\tau_d^B(a')=d$ for all $d\in D_{m+1}$ and $B\cap M=D_{m+1}$.
In particular, $B\cap X=\varnothing$ and $B\cap V_n=D_n$ for all $n\le m+1$.
\item\label{item:theta-labels}
For all $n\le m+1$ and $d,e\in D_{m+1}$ we have $U_n^B(d,e)=U_n^M(d,e)$.
\item\label{item:theta-functions}
For all $n\le m$, $i<q_n$ and $d,e\in D_{m+1}$, if $f_{n,i}^M(d)=e$,
then $f_{n,i}^B(d)=e$.
\item\label{item:theta-steps}
Let $n\le m$, $k\le q_n$ and $z_0,\ldots,z_k\in B$. If $z_0\in D_n$ and
$z_{r+1}\in F_n^B(z_r)$ for all $r<k$, then $z_0,\ldots,z_k\in D_{n+1}$.
\end{enumerate}
\end{claim}
\begin{proof}[Proof of the claim]
\ref{item:theta-copy} Define $\iota\colon D_{m+1}\to B$ by $\iota(d)\coloneqq\tau_d^B(a')$.
For distinct $d,e\in D_{m+1}$, the literal $\tau_d\ne\tau_e$ is a
conjunct of $\theta$, so $\iota$ is injective. For each $j<|u|$,
$a_j\in D_0\subseteq D_{m+1}$ and $u_j=\tau_{a_j}(u)$ is a conjunct
of $\theta$, so $\iota(a_j)=a'_j$.
Rename $\iota(d)$ as $d$ for each $d\in D_{m+1}$ and send the remaining
elements of $B$ to distinct points outside $M$. We continue to write $B$
for the resulting isomorphic copy of $B$ and $a'$ for the image of the tuple.
Then
$a'=a$, $\tau_d^B(a')=d$ for all $d\in D_{m+1}$ and $B\cap M=D_{m+1}$.
Since $D_n\subseteq D_{m+1}\subseteq A$ and $X\subseteq M\setminus A$,
we have $B\cap X=\varnothing$ and $B\cap V_n=D_n$ for $n\le m+1$.

\ref{item:theta-labels} Fix $d,e\in D_{m+1}$ and $n\le m+1$. Let $i<q_n$ be the unique
index such that $M\models R_{n,i}(d,e)$. Then $R_{n,i}(\tau_d,\tau_e)$
is a conjunct of $\theta$, so $B\models R_{n,i}(d,e)$ by \ref{item:theta-copy}. Hence
$U_n^B(d,e)=i/q_n=U_n^M(d,e)$.

\ref{item:theta-functions} If $f_{n,i}^M(d)=e$, then
$f_{n,i}(\tau_d)=\tau_e$ is a conjunct of $\theta$. Evaluating at $a'$
in the copy from \ref{item:theta-copy} gives $f_{n,i}^B(d)=e$.

\ref{item:theta-steps} We prove by induction on $r\le k$ that
$z_r$ can be reached from $D_n$ in $M$ in $r$ steps using $F_n^M$.
This holds for $r=0$ since $z_0\in D_n$. Suppose $r<k$ and $z_r$ is
reached in $r$ such steps. Then $F_n^M(z_r)\subseteq D_{n+1}$ since
$r+1\le q_n$. Thus $z_r$ and all $f_{n,i}^M(z_r)$ belong to
$D_{n+1}\subseteq D_{m+1}$, so \ref{item:theta-functions} gives
$F_n^B(z_r)=F_n^M(z_r)$. Hence $z_{r+1}\in F_n^M(z_r)$, proving the
induction step. As $k\le q_n$, all $z_r$ belong to $D_{n+1}$.
\end{proof}

\medskip
\noindent\emph{Choice of phases on $B$ and $M$.}
Work with the copy of $(B,a')$ given by Claim~\ref{clm:theta}.
Fix witnesses $t^M,s_n^M$ and $t^B,s_n^B$ for $M,B\in\K$.
If $D_{m+1}\ne\varnothing$, fix $d_*\in D_{m+1}$ and translate $t^B$
so that $t^B(d_*)=t^M(d_*)$ by Lemma~\ref{lem:basic}\ref{item:unique}.
For $d\in D_{m+1}$, Claim~\ref{clm:theta}\ref{item:theta-labels} gives
$U_{m+1}^B(d_*,d)=U_{m+1}^M(d_*,d)$. Thus $t^B(d)=t^M(d)+h_d/q_m$ by
Definition~\ref{def:class}\eqref{eq:colour}, where
\[
 h_d\coloneqq\frac{s_{m+1}^M(d_*,d)-s_{m+1}^B(d_*,d)}{r_m}.
\]
In particular $|h_d|\le60/r_m$. If $D_{m+1}=\varnothing$, we take
$(h_d:d\in D_{m+1})$ to be the empty family. Since $F_m^M(d)\subseteq A$
for $d\in D_m$, apply Lemma~\ref{lem:potential} with $D=D_m$ to obtain
$h_x\in\R$ with $|h_x|\le1/4$ for all $x\in X$.
For $i,j\in V_{m+1}$ and $n\le m+1$ put
$\Delta_n(i,j)\coloneqq(q_n/q_m)(h_i-h_j)$. We claim that
\begin{equation}\label{eq:match}
 s_n^B(i,j)=s_n^M(i,j)+\Delta_n(i,j)
 \qquad(i,j\in D_{m+1},\ n\le m+1).
\end{equation}
Indeed, by Claim~\ref{clm:theta}\ref{item:theta-labels} and
Definition~\ref{def:class}\eqref{eq:colour}, \eqref{eq:match} holds modulo
$q_n\Z$. Since $q_n\le q_{m+1}=r_mq_m$, we have
$|\Delta_n(i,j)|\le r_m(|h_i|+|h_j|)\le r_m(60/r_m+60/r_m)=120$.
Thus the two sides differ by at most $60+120<q_n$ and are equal.

\medskip
\noindent\emph{Construction of the extension $N$.}
By Claim~\ref{clm:theta}\ref{item:theta-copy}, $B\cap X=\varnothing$.
On $B\cup X$ define an $L$-structure $N$ extending $B$. Put $t^N|_B\coloneqq t^B$ and
$t^N(x)\coloneqq t^M(x)+h_x/q_m$ for $x\in X$. For $x\in X$ and $n<m$
put $f_{n,i}^N(x)\coloneqq f_{n,i}^M(x)$ if this value belongs to $V_n$,
and $f_{n,i}^N(x)\coloneqq x$ otherwise. By the choice of $m$,
$|V_m|=|D_m|+|X|<q_m/2<q_m$. Enumerate $V_m$ as
$(w_i:i<|V_m|)$. For each $x\in X$ let
$f_{m,i}^N(x)\coloneqq w_i$ for $i<|V_m|$ and
$f_{m,i}^N(x)\coloneqq x$ for $|V_m|\le i<q_m$. Thus
$F_m^N(x)=\{x\}\cup V_m=V_m$ since $X\subseteq V_m$.
Above level $m$ let all functions fix every $x\in X$.

At each level $n$ take $s_n^N|_{B^2}\coloneqq s_n^B$ and
$s_n^N(x,x)\coloneqq0$ for $x\in X$. For $n\le m$ put
\begin{equation}\label{eq:move}
 s_n^N(i,j)\coloneqq s_n^M(i,j)+\Delta_n(i,j)\qquad(i,j\in V_n).
\end{equation}
Since $V_n\cap B=D_n$ by Claim~\ref{clm:theta}\ref{item:theta-copy},
these prescriptions agree on $D_n^2$ by \eqref{eq:match}.
For each $n<\omega$ and each two-element subset $\{i,j\}$ of $N$ for which
$s_n^N(i,j)$ has not yet been defined, use Lemma~\ref{lem:basic}\ref{item:central}
to make a central choice of $s_n^N(i,j),s_n^N(j,i)$ at level $n$ relative to $t^N$.

Fix $n\le m$. For $i\in X$ we have $|h_i|\le1/4$ by
Lemma~\ref{lem:potential}. For $i\in D_n\subseteq D_{m+1}$ we have
$|h_i|\le60/r_m<1/4$ since $r_m\ge1001$ by Definition~\ref{def:language}.
Since $q_n\le q_m$, for $i,j\in V_n$ we obtain
$|\Delta_n(i,j)|\le(q_n/q_m)(|h_i|+|h_j|)\le1/2$.
For distinct $i,j\in V_n$, Definition~\ref{def:class}\eqref{eq:pair}
gives $s_n^M(i,j)\ge c_n^M(i,j)\ge6$ since $s_{n+1}^M(i,j)\ge0$.
Applying the same bound to $(j,i)$ and using
Definition~\ref{def:class}\eqref{eq:sum} gives
$s_n^M(i,j)=60-s_n^M(j,i)\le54$. Hence \eqref{eq:move} gives
$s_n^N(i,j)\in[6-1/2,54+1/2]\subseteq[0,60]$ for $i\ne j$,
and $s_n^N(i,i)=0$ since $\Delta_n(i,i)=0$.

To define the relations of $N$, fix $n<\omega$ and define $W_n\colon N^2\to\T$
by $W_n(i,j)\coloneqq t^N(j)-t^N(i)+s_n^N(i,j)/q_n$.
On $B^2$ we have $W_n=U_n^B$ by Definition~\ref{def:class}\eqref{eq:colour} in $B$.
Suppose $n\le m$. For $i\in V_n$ we have $t^N(i)=t^M(i)+h_i/q_m$,
by the choice of $t^B$ if $i\in D_n$ and by the definition of $t^N$ if $i\in X$.
Thus for $i,j\in V_n$, \eqref{eq:move} and
$\Delta_n(i,j)/q_n=(h_i-h_j)/q_m$ give
\[
 W_n(i,j)=t^M(j)-t^M(i)+\frac{s_n^M(i,j)}{q_n}
          +\frac{h_j-h_i}{q_m}+\frac{h_i-h_j}{q_m}=U_n^M(i,j).
\]
The labels of $B$ and $M$ agree on $D_n^2$ by Claim~\ref{clm:theta}\ref{item:theta-labels}.

For every $n<\omega$ and $i,j\in N$ we have $q_nW_n(i,j)=0$ in $\T$.
Indeed, the labels of level $n$ in $B$ and $M$ are multiples of $1/q_n$,
and $W_n(i,i)=0$. On each remaining pair the central choice gives
$s_n^N(i,j)=q_n(t^N(i)-t^N(j))$ in $\T$, as required.
Thus Definition~\ref{def:class}\eqref{eq:grid} holds on $N^2$.
For $k<q_n$ let $R_{n,k}^N\coloneqq\{(i,j)\in N^2:W_n(i,j)=k/q_n\}$.
By Lemma~\ref{lem:basic}\ref{item:grid} each pair belongs to exactly one
such relation, so $N\models T_0$. Moreover, $U_n^N=W_n$ by construction,
which proves Definition~\ref{def:class}\eqref{eq:colour}.
In particular, $N$ extends $B$ and has the same labels as $M$ on $V_n^2$ for $n\le m$.

Definition~\ref{def:class}\eqref{eq:sum} holds on $B^2$ since $s_n^N|_{B^2}=s_n^B$,
and on each pair with a central choice by definition.
For $n\le m$ and distinct $i,j\in V_n$, the identity
$\Delta_n(j,i)=-\Delta_n(i,j)$ and \eqref{eq:move} give
$s_n^N(i,j)+s_n^N(j,i)=s_n^M(i,j)+s_n^M(j,i)=60$.

\enlargethispage{3pt}
\medskip
\noindent\emph{Verification that $N\in\K$.}
To verify Definition~\ref{def:class}\eqref{eq:pair}, fix $n<\omega$
and distinct $i,j\in N$. If $i,j\in B$, then $F_n^N(i)=F_n^B(i)$
since $N$ extends $B$, so $c_n^N(i,j)=c_n^B(i,j)$.
As $s_k^N|_{B^2}=s_k^B$ for $k=n,n+1$, the inequality follows from
Definition~\ref{def:class}\eqref{eq:pair} in $B$.
A central choice for $\{i,j\}$ at level $n$ gives
$s_n^N(i,j)\ge29$. Since $c_n^N(i,j)\le10$, $s_{n+1}^N(i,j)\le60$ and
$r_n\ge1001$, we have $c_n^N(i,j)+s_{n+1}^N(i,j)/r_n\le10+60/r_n<11$.
Only pairs $(i,j)\in V_n^2\setminus B^2$ with $n\le m$ remain.
At least one of $i,j$ then lies in $X$.

Suppose $n<m$. If $i\in X$, then $F_n^N(i)=F_n^M(i)\cap V_n$ by
the definition of the functions, and $j\in V_n$. If $i\in D_n$, then
$j\in X$ belongs neither to $F_n^M(i)\subseteq A$ nor to
$F_n^N(i)\subseteq B$. Thus $c_n^N(i,j)=c_n^M(i,j)$ in both cases.
Since $V_n\subseteq V_{n+1}$ and $n+1\le m$, we may apply \eqref{eq:move}
at both levels. As $q_{n+1}=r_nq_n$, we have
$\Delta_{n+1}(i,j)=r_n\Delta_n(i,j)$. Hence, by
Definition~\ref{def:class}\eqref{eq:pair} in $M$,
\[
\begin{aligned}
 s_n^N(i,j)&=s_n^M(i,j)+\Delta_n(i,j)\\
 &\ge c_n^M(i,j)+\frac{s_{n+1}^M(i,j)}{r_n}+\Delta_n(i,j)\\
 &=c_n^N(i,j)+\frac{s_{n+1}^M(i,j)+\Delta_{n+1}(i,j)}{r_n}
 =c_n^N(i,j)+\frac{s_{n+1}^N(i,j)}{r_n}.
\end{aligned}
\]
At $n=m$, if $i\in X$, then $c_m^N(i,j)=6$ and
Lemma~\ref{lem:potential}\eqref{eq:out} gives $s_m^N(i,j)\ge6+60/r_m$.
If $i\in D_m$ and $j\in X$, use Lemma~\ref{lem:potential}\eqref{eq:in}
with $\ell=1$ to obtain $s_m^N(i,j)\ge10+60/r_m$.

We now verify Definition~\ref{def:class}\eqref{eq:walk} in $N$.
Fix $n<\omega$. By Lemma~\ref{lem:basic}\ref{item:reduce} it suffices
to consider a walk $P=(a_0,\ldots,a_\ell)$ in $N$ of length
$1\le\ell\le q_n$ with distinct vertices,
$a_1\notin F_n^N(a_0)$, $s_n^N(a_i,a_{i+1})<29$ for $i<\ell$, and
$a_{i+1}\in F_n^N(a_i)$ for $1\le i<\ell$.
If $a_0,a_1\in B$, then $P$ lies in $B$ by closure under the functions,
so the required inequality holds since $B\in\K$.

Suppose now that $a_0$ or $a_1$ lies in $X$. Since $s_n^N(a_0,a_1)<29$
excludes a central choice, \eqref{eq:move} applies, so $n\le m$ and
$a_0,a_1\in V_n$. If $a_0\in X$, then $n<m$ since $F_m^N(a_0)=V_m$,
and $F_n^N(a_0)=F_n^M(a_0)\cap V_n$. Otherwise $a_0\in D_n$ and
$a_1\in X$ is outside $F_n^M(a_0)\subseteq A$.
Thus $a_1\notin F_n^M(a_0)$ in either case.

For $1\le i<\ell$, if $a_i\in X$ then $a_{i+1}\in F_n^N(a_i)\subseteq V_n$.
If $a_1,\ldots,a_\ell$ all lie in $X$, every step lies in $V_n^2$.
Otherwise let $j$ be the least positive index with $a_j\in B$.
Then $a_j\in V_n$ since $a_1\in V_n$ and, if $j>1$, $a_{j-1}\in X$.
Thus $a_j\in D_n$ by Claim~\ref{clm:theta}\ref{item:theta-copy}.
As $B$ is a substructure of $N$,
the remaining $\ell-j\le q_n$ steps satisfy
$a_{i+1}\in F_n^B(a_i)$ for $j\le i<\ell$. Applying
Claim~\ref{clm:theta}\ref{item:theta-steps} with $k=\ell-j$ and
$z_r=a_{j+r}$ for $0\le r\le k$, we obtain
$a_j,\ldots,a_\ell\in D_{n+1}$.
In either case, for each $i<\ell$ the pair $(a_i,a_{i+1})$ lies in
$V_n^2$ or in $D_{n+1}^2$. On $V_n^2$ we use \eqref{eq:move}, and on
$D_{n+1}^2$ we use \eqref{eq:match} since $D_{n+1}\subseteq D_{m+1}\subseteq B$
and $s_n^N|_{B^2}=s_n^B$. Thus, by Definition~\ref{def:language},
\[
 e_n^N(a_i,a_{i+1})-e_n^M(a_i,a_{i+1})
 =s_n^N(a_i,a_{i+1})-s_n^M(a_i,a_{i+1})
 =\Delta_n(a_i,a_{i+1}).
\]
Summing over $i<\ell$ gives
\begin{equation}\label{eq:walk-transfer}
\begin{aligned}
 e_n^N(P)-e_n^M(P)
 &=\sum_{i<\ell}\Delta_n(a_i,a_{i+1})
 =\frac{q_n}{q_m}\sum_{i<\ell}(h_{a_i}-h_{a_{i+1}})\\
 &=\frac{q_n}{q_m}(h_{a_0}-h_{a_\ell})
 =\Delta_n(a_0,a_\ell),
\end{aligned}
\end{equation}
since for each $0<i<\ell$ the term $-h_{a_i}$ in the summand indexed
by $i-1$ cancels with $h_{a_i}$ in the next summand.

Suppose first that $n=m$ and $a_\ell\in X$. Then $a_0\in D_m$ since
$a_1\in V_m\setminus F_m^N(a_0)$ and $F_m^N(x)=V_m$ for every $x\in X$.
For $1\le i<\ell$, if $a_i\in B$, then
$a_{i+1}\in F_m^N(a_i)=F_m^B(a_i)\subseteq B$ since $B$ is a substructure of $N$.
As $a_\ell\notin B$, backward induction gives $a_1,\ldots,a_\ell\in X$. Thus
\eqref{eq:walk-transfer} and Lemma~\ref{lem:potential}\eqref{eq:in} give
\[
 e_m^N(P)=e_m^M(P)+h_{a_0}-h_{a_\ell}
 \ge\beta_{m,\ell}+\frac{60}{r_m}
 \ge\beta_{m,\ell}+\frac{s_{m+1}^N(a_0,a_\ell)}{r_m}.
\]

It remains to consider walks for which either $n<m$, or $n=m$ and
$a_\ell\in B$. In both situations we have
\[
 s_{n+1}^N(a_0,a_\ell)=s_{n+1}^M(a_0,a_\ell)+\Delta_{n+1}(a_0,a_\ell).
\]
Indeed, if $n<m$, this is \eqref{eq:move} at level $n+1$ since all
vertices lie in $V_{n+1}$. If $n=m$ and $a_\ell\in B$, then $a_0\in D_m$
as above and $a_\ell\in B\cap V_{m+1}=D_{m+1}$ by
Claim~\ref{clm:theta}\ref{item:theta-copy}. Thus \eqref{eq:match} applies
to $(a_0,a_\ell)$ at level $m+1$.

All vertices of $P$ lie in $M$, and we have shown that
$a_1\notin F_n^M(a_0)$. Hence Definition~\ref{def:class}\eqref{eq:walk}
applies to $P$ in $M$. It does not require $a_{i+1}\in F_n^M(a_i)$
for $1\le i<\ell$. Combining the resulting inequality with
\eqref{eq:walk-transfer} and using $\Delta_{n+1}=r_n\Delta_n$, we obtain
\[
 e_n^N(P)\ge\beta_{n,\ell}
 +\frac{s_{n+1}^M(a_0,a_\ell)+\Delta_{n+1}(a_0,a_\ell)}{r_n}
 =\beta_{n,\ell}+\frac{s_{n+1}^N(a_0,a_\ell)}{r_n}.
\]
This proves Definition~\ref{def:class}\eqref{eq:walk} in $N$. Thus $N\in\K$.

\medskip
Finally, $a'=a$ by Claim~\ref{clm:theta}\ref{item:theta-copy}. By definition,
$O=V_0$ contains the values in $M$ of all subterms of $\varphi$ at $(a,b)$.
For each subterm $f_{n,i}(w)$ of $\varphi$ put $d\coloneqq w^M(a,b)$ and
$e\coloneqq f_{n,i}^M(d)$. If $d\in D_0$, then $e\in O\cap A=D_0$
since $A$ is a substructure of $M$. Thus $f_{n,i}^B(d)=e$ by
Claim~\ref{clm:theta}\ref{item:theta-functions}, and $f_{n,i}^N(d)=e$
since $N$ extends $B$. If $d\in X$, then $f_{n,i}^N(d)=e$ by the
definition of $N$ since $n<m$ and $e\in O\subseteq V_n$.
By induction, $w^N(a',b)=w^M(a,b)$ for every subterm $w$ of $\varphi$.
For each $n<m$, the construction of $N$ gives $U_n^N=W_n=U_n^M$ on
$V_n^2$, hence on $O^2$ since $O=V_0\subseteq V_n$.
As $\varphi$ is an $L_{<m}$-formula, every atomic subformula of $\varphi$
has the same truth value at $(a',b)$ in $N$ as at $(a,b)$ in $M$.
Since $\varphi$ is quantifier-free, $N\models\varphi(a',b)$.
Transporting the extension $N$ back along
the isomorphism in Claim~\ref{clm:theta}\ref{item:theta-copy} gives
the required extension of the original $B$.
\end{proof}

\section{The model completion and simplicity}

\begin{proposition}\label{prop:mc}
The theory $\U$ has a complete model completion $T$ with quantifier
elimination. If $N\models T$ is $\kappa$-saturated and $B\in\K$ has
size less than $\kappa$, then $B$ embeds in $N$ over any common
substructure.
\end{proposition}
\begin{proof}
For each quantifier-free $L$-formula $\varphi(u,v)$ let $\Theta_\varphi$
consist of the quantifier-free formulas $\theta(u)$ such that whenever
$M\in\K$, $a\in M^{|u|}$ and $M\models\theta(a)$, some extension of $M$
in $\K$ realizes $\varphi(a,v)$. By Lemma~\ref{lem:extension}, if
$M\in\K$ and $M\models\exists v\,\varphi(a,v)$, then $M\models\theta(a)$ for some
$\theta\in\Theta_\varphi$. By compactness there is a finite disjunction
$\theta_\varphi$ of members of $\Theta_\varphi$ (possibly $\bot$) such that
$\U\models\forall u\,(\exists v\,\varphi(u,v)\to\theta_\varphi(u))$.
Thus for every $M\in\K$ and $a\in M^{|u|}$ we have
$M\models\theta_\varphi(a)$ if and only if some extension of $M$ in
$\K$ realizes $\varphi(a,v)$.
The forward implication follows from the definition of $\Theta_\varphi$.
Conversely, $\theta_\varphi(a)$ holds in any such extension and hence
in $M$, since $\theta_\varphi$ is quantifier-free.

Since $\U$ is universal, it is inductive. The preceding equivalence
holds in particular for conjunctions of literals, so Robinson's criterion
\cite[Theorem~5.5.1]{Rob} gives a model completion $T$ of $\U$.

Let $M\models T$ and $a\in M^{|u|}$. If $M\models\theta_\varphi(a)$,
some extension $M'\in\K$ of $M$ realizes $\varphi(a,v)$. Extend $M'$
to a model $M''$ of $T$. Since $\varphi$ is quantifier-free,
$M''\models\exists v\,\varphi(a,v)$, and $M\preccurlyeq M''$ by model
completeness. Hence $M\models\exists v\,\varphi(a,v)$. The converse
holds already in $\U$, so for every quantifier-free $\varphi(u,v)$ we
have $T\models\forall u\,(\exists v\,\varphi(u,v)\leftrightarrow
\theta_\varphi(u))$. This gives quantifier elimination by induction on
formulas, using $\forall v\,\chi\equiv\neg\exists v\,\neg\chi$.
Since every atomic $L$-formula contains a variable, every sentence is
equivalent modulo $T$ to $\top$ or $\bot$. Hence $T$ is complete.

Finally, let $A$ be a common substructure of $B$ and $N$ as in the
statement. Extend $B$ to a model of $T$. By quantifier elimination the
identity on $A$ is a partial elementary map from this model to $N$.
Extend it to $B$ one element at a time by $\kappa$-saturation of $N$,
since the domain always has size at most $|B|<\kappa$.
\end{proof}

From now on, we work in a monster model $\C$ of $T$.
As usual, all parameter sets and tuples under consideration are small,
and $2^{\aleph_0}$ is smaller than the degree of saturation.
We write $\bdd$ for bounded closure. We represent each bounded
closure and each intersection of bounded closures, up to interdefinability,
by the small set of its members that have countable representatives
\cite[Chapter~15]{Cas}.
Write $a\equiv_C b$ if
$\tp(a/C)=\tp(b/C)$. Fix witnesses $t,s_n$ for $\C\in\K$.

\begin{proposition}\label{prop:simple}
The theory $T$ is simple and $1$-based. For real sets $A,B,C\subseteq\C$,
nonforking independence is given by
\[
 A\ind_C B\quad\Longleftrightarrow\quad
 \cl A\cap\cl B\subseteq\cl C .
\]
\end{proposition}
\begin{proof}
We verify the Kim--Pillay criterion \cite[Definition~4.1 and
Theorem~4.2]{KP} for the relation on the right. Invariance, symmetry
and monotonicity are immediate. Finite character follows since each
term involves only finitely many variables.
For $C\subseteq D\subseteq B$, the inclusion
$\cl A\cap\cl B\subseteq\cl C$ is equivalent to the conjunction of
$\cl A\cap\cl B\subseteq\cl D$ and $\cl A\cap\cl D\subseteq\cl C$,
giving transitivity.

Since all function symbols are unary and there are no constants,
$\cl A=\bigcup_{a\in A}\cl a$ for every $A\subseteq\C$.
In particular, $\cl{AC}=\cl A\cup\cl C$, so adjoining the base $C$
to either side leaves the relation unchanged.
For local character, for each $d\in\cl A\cap\cl B$
choose $b_d\in B$ with $d\in\cl{b_d}$. The set of these $b_d$ has
size at most $|A|+\aleph_0$, hence at most $|T|$ for finite $A$,
and serves as a base.
For extension from $B$ to $B'\supseteq B$, disjointly amalgamate
$\cl{ABC}$ and $\cl{B'C}$ over $\cl{BC}$ (by Lemma~\ref{lem:universal})
and embed the amalgam in $\C$ over $\cl{B'C}$ by
Proposition~\ref{prop:mc}. If $A$ was
independent from $B$ over $C$ for this relation, its image is
independent from $B'$ over $C$ and has the same type over $BC$ by
quantifier elimination.

For the independence theorem over models, let $M\preccurlyeq\C$ be small, and
let $B_1,B_2$ be small substructures containing $M$ with
$B_1\cap B_2=M$. It suffices to consider substructures since we may
replace the parameter sets by the substructures they generate.
Suppose $a_1\equiv_M a_2$ and $\cl{Ma_i}\cap B_i=M$ for $i=1,2$.
Take a copy $A$ of $\cl{Ma_1}$ over $M$ meeting $B_1\cup B_2$ exactly
in $M$, and write $a$ for the copy of $a_1$. There are isomorphisms
$A\to\cl{Ma_i}$ over $M$ sending $a$ to $a_i$.
On $A\cup B_i$ copy the structure on $\cl{Ma_i}\cup B_i$ using
this isomorphism and the identity on $B_i$. On $B_1\cup B_2$ take
the given structure. These three structures agree on intersections
and cover every pair, so they determine an $L$-structure $N\models T_0$
on $A\cup B_1\cup B_2$.

Fix $c\in M$ and put $\mathcal S\coloneqq\{A\cup B_1,A\cup B_2,B_1\cup B_2\}$.
For each $S\in\mathcal S$
choose witnesses $t^S,s_n^S$ to $S\in\K$. By Lemma~\ref{lem:basic}\ref{item:unique}
we may translate each $t^S$ by $-t^S(c)$. By the same lemma the witnesses
now agree on intersections. Put $t^N\coloneqq\bigcup_{S\in\mathcal S}t^S\colon N\to\T$
and $s_n^N\coloneqq\bigcup_{S\in\mathcal S}s_n^S\colon N^2\to[0,60]$
for $n<\omega$. Given $x,y\in N$, choose $S\in\mathcal S$ containing both.
Since $S$ is a substructure of $N$, we have $U_n^N(x,y)=U_n^S(x,y)$
and $F_n^N(x)=F_n^S(x)$. Thus $s_n^N(x,x)=0$ and the conditions in
Definition~\ref{def:class}\eqref{eq:colour}--\eqref{eq:pair} hold for
$(x,y)$ in $N$ as in $S$.

By Lemma~\ref{lem:basic}\ref{item:reduce} it suffices to check
Definition~\ref{def:class}\eqref{eq:walk} for walks $P=(x_0,\ldots,x_\ell)$
in $N$ with $1\le\ell\le q_n$, $x_1\notin F_n^N(x_0)$ and
$x_{i+1}\in F_n^N(x_i)$ for $1\le i<\ell$.
Choose $S\in\mathcal S$ containing $x_0,x_1$. Since
$F_n^N(x)=F_n^S(x)\subseteq S$ for $x\in S$, all $x_i$ lie in $S$ by
induction. The inequality for $P$ in $N$ is therefore the same as in
$S$, where it holds. Thus $N\in\K$.
Embed $N$ in $\C$ over $B_1\cup B_2$ by Proposition~\ref{prop:mc}.
The image $a'$ of $a$ satisfies $a'\equiv_{B_i}a_i$ for $i=1,2$
by quantifier elimination, and
$\cl{Ma'}\cap(B_1\cup B_2)=M$. The Kim--Pillay criterion now gives
simplicity and the asserted description of nonforking for real sets.

For $1$-basedness it suffices to show that
$e\ind_{\bdd(e)\cap\bdd(f)} f$ for all tuples $e,f$ of hyperimaginaries.
We use the forking calculus for hyperimaginaries
\cite[Corollary~16.15 and Propositions~16.16, 16.18, 16.19]{Cas}.
By extension choose real representatives $a,b$ of $e,f$, respectively,
first $a$ with $a\ind_e f$ and then $b$ with $b\ind_f a$.
Put $D\coloneqq\cl a\cap\cl b$. For $d\in D$, definability over each
of $a,b$ gives $d\ind_f d$, hence $d\in\bdd(f)$. Now
$a\ind_e\bdd(f)$ gives $d\ind_e d$, hence $d\in\bdd(e)$.
Thus $D\subseteq\bdd(e)\cap\bdd(f)$. By the real case $a\ind_D b$,
so $\bdd(e)\ind_D\bdd(f)$. Base monotonicity gives the conclusion.
\end{proof}

\begin{remark}
The theory $T$ has strong stable forking. Indeed, for tuples $e,f$ of
ordinary imaginaries, the real set $D$ in the proof of
Proposition~\ref{prop:simple} is contained in
$C\coloneqq\acl^{\mathrm{eq}}(e)\cap\acl^{\mathrm{eq}}(f)$, since a real
element bounded over imaginaries is algebraic over them. Thus
$\bdd(e)\ind_D\bdd(f)$ implies $e\ind_C f$ by base monotonicity.
The conclusion follows from Kim and Pillay \cite[Proposition~2.8]{KPsf}.
\end{remark}

\section{The Lascar group and failure of elimination}\label{sec:failure}

\begin{definition}
Let $E$ be a type-definable equivalence relation over $\varnothing$
on tuples from $\C$ of a fixed small length. Write $a_E$ for the class of $a$.
The hyperimaginary $a_E$ is \emph{bounded} if its orbit under $\Aut(\C)$
is small and \emph{eliminable} if it is interdefinable with a small
sequence $d$ of ordinary imaginaries, i.e., if for some such $d$,
$\Aut(\C/d)=\Aut(\C/a_E)=\{\sigma\in\Aut(\C):E(a,\sigma a)\}$.
Here $\Aut(\C/d)$ is the pointwise stabilizer of $d$.
A theory \emph{eliminates hyperimaginaries} if every hyperimaginary is eliminable.
\end{definition}

Let $\Autf_L(\C)$ denote the subgroup of $\Aut(\C)$ generated by
the pointwise stabilizers of small elementary submodels. Recall
that $\Gal_L(T)\coloneqq\Aut(\C)/\Autf_L(\C)$, and that Lascar
strong types over $\varnothing$ are the orbits of $\Autf_L(\C)$.

\begin{proposition}\label{prop:group}
For $\sigma\in\Aut(\C)$ the value $\rho(\sigma)\coloneqq t(\sigma a)-t(a)$
is independent of $a\in\C$. The map $\rho$ induces an isomorphism
$\Gal_L(T)\cong\T$ of topological groups.
\end{proposition}
\begin{proof}
By Lemma~\ref{lem:basic}\ref{item:unique}, the phase map $t\circ\sigma$
is a translate of $t$. Thus $t(\sigma a)-t(a)$ is independent of $a$.
For $\sigma,\tau\in\Aut(\C)$ and $a\in\C$ we have
$\rho(\sigma\tau)=t(\sigma\tau a)-t(a)
=(t(\sigma\tau a)-t(\tau a))+(t(\tau a)-t(a))
=\rho(\sigma)+\rho(\tau)$, so $\rho\colon\Aut(\C)\to\T$ is a homomorphism.

For surjectivity, fix $u\in\T$. The singleton model of $T_0$ with
label $0$ at every level belongs to $\K$ with any phase and all $s_n$
zero. Indeed, Definition~\ref{def:class}\eqref{eq:colour} reduces to
$0=0$ and there are no pairs of distinct points or walks.
Amalgamate two disjoint copies $\{a\},\{b\}$ over $\varnothing$ as in
the proof of Lemma~\ref{lem:universal}. Since the phase maps agree
trivially on $\varnothing$, we may prescribe $t^A(a)=0$ and $t^A(b)=u$
in the amalgam $A\in\K$.
Identify $A$ with a substructure of $\C$ by Proposition~\ref{prop:mc}.
By Lemma~\ref{lem:basic}\ref{item:unique}, $t|_A$ is a translate of $t^A$,
so $t(b)-t(a)=u$. Since $a\mapsto b$ is an isomorphism of singleton
substructures, it is a partial elementary map by quantifier elimination. By homogeneity
it extends to $\sigma\in\Aut(\C)$, whence $\rho(\sigma)=t(b)-t(a)=u$.

If $\sigma$ fixes a small $M\preccurlyeq\C$ pointwise, then
$\rho(\sigma)=t(\sigma a)-t(a)=0$ for any $a\in M$. Such automorphisms
generate $\Autf_L(\C)$, so $\Autf_L(\C)\subseteq\ker\rho$.
Conversely, suppose $\rho(\sigma)=0$
and take a small $M\preccurlyeq\C$. The set $B\coloneqq M\cup\sigma M$
is a substructure. As in Lemma~\ref{lem:universal}, form the amalgam $P$
of $B$ and a disjoint copy $N$ of $M$, taking $t^P\coloneqq t|_B\cup t^N$
for any phase map $t^N$ on $N$.
For $b\in B$, $c\in N$ and $n<\omega$, let $v_n(b,c)\in[0,1)$ be
the unique representative of $q_n(t^P(b)-t^P(c))$ modulo $\Z$.
Make the central choice (Lemma~\ref{lem:basic}\ref{item:central})
$s_n^P(b,c)\coloneqq29+v_n(b,c)$, $s_n^P(c,b)\coloneqq31-v_n(b,c)$.
For $b\in M$ we have $t^P(\sigma b)=t(b)+\rho(\sigma)=t^P(b)$.
Hence for every $c\in N$ and $n<\omega$, uniqueness gives
$v_n(\sigma b,c)=v_n(b,c)$, so $s_n^P(\sigma b,c)=s_n^P(b,c)$ and
$s_n^P(c,\sigma b)=s_n^P(c,b)$. By Definition~\ref{def:class}\eqref{eq:colour},
$U_n^P(\sigma b,c)=U_n^P(b,c)$ and $U_n^P(c,\sigma b)=U_n^P(c,b)$.
Thus $\sigma|_M\cup\mathrm{id}_N$ is an isomorphism from $M\cup N$
onto $\sigma M\cup N$. Embed $P$ in $\C$ over $B$ by Proposition~\ref{prop:mc}.
By quantifier elimination, $N\preccurlyeq\C$ and the isomorphism is elementary.
By homogeneity it extends to $\tau\in\Aut(\C/N)$. Now $\tau^{-1}\sigma$ fixes $M$
pointwise, so $\sigma\in\Autf_L(\C)$.

Since $\ker\rho=\Autf_L(\C)$, $\rho$ induces a group isomorphism
$\bar\rho\colon\Gal_L(T)\to\T$ given for $\sigma\in\Aut(\C)$ by
$\bar\rho(\sigma\Autf_L(\C))\coloneqq\rho(\sigma)$.

Enumerate a small model $M\preccurlyeq\C$ by $\bar m=(m_i)_{i<|M|}$
and let $\bar x=(x_i)_{i<|M|}$ be the corresponding tuple of variables.
Let $X$ be the compact space of complete types $p(\bar x)$ over $M$ extending
$\tp(\bar m/\varnothing)$. By saturation and homogeneity every $p\in X$
is of the form $p_\sigma\coloneqq\tp(\sigma\bar m/M)$ for some
$\sigma\in\Aut(\C)$. Lascar \cite{Las} introduced the logic topology on
$\Gal_L(T)$ for $G$-compact theories (see also \cite[\S4]{LP} for arbitrary
theories). We use its description as the quotient topology under the map
$\nu\colon X\to\Gal_L(T)$ given by $\nu(p_\sigma)\coloneqq\sigma\Autf_L(\C)$
\cite[\S4]{Zie}.

Put $a\coloneqq m_0$. For each $n<\omega$ define $u_n\colon X\to\T$ by
$u_n(p)\coloneqq i/q_n$, where $i<q_n$ is the unique index such that
$R_{n,i}(a,x_0)\in p$. If $u_n(p)=i/q_n$, then $u_n$ takes this same
value at every point of the clopen neighborhood
$\{p'\in X:R_{n,i}(a,x_0)\in p'\}$ of $p$. Thus $u_n$ is locally constant
and hence continuous. Since $(\bar\rho\circ\nu)(p_\sigma)=\rho(\sigma)$,
Definition~\ref{def:class}\eqref{eq:colour} gives
\[
 u_n(p_\sigma)=U_n(a,\sigma a)
 =(\bar\rho\circ\nu)(p_\sigma)+\frac{s_n(a,\sigma a)}{q_n}
 \quad\text{in }\T.
\]
Thus in the usual circle metric $d$ we have
$d(u_n(p_\sigma),(\bar\rho\circ\nu)(p_\sigma))\le s_n(a,\sigma a)/q_n\le60/q_n$
for every $\sigma\in\Aut(\C)$. As $60/q_n\to0$, the maps $u_n$ converge
uniformly on $X$ to $\bar\rho\circ\nu$. Hence $\bar\rho\circ\nu$ is continuous.
Since $\nu$ is a quotient map, $\bar\rho$ is continuous and hence a
homeomorphism by compactness of $\Gal_L(T)$ and the Hausdorff property of $\T$.
\end{proof}

\begin{remark}
Let $p$ be the strong type over $\varnothing$ of an enumeration of a
small model of $T$. By Dobrowolski, Kim and Lee
\cite[Remark~4.6 and \S5.1]{DKL}, the first homology group $H_1(p)$ is
isomorphic to the abelianization of the identity component of $\Gal_L(T)$.
Since $\T$ is connected and abelian, Proposition~\ref{prop:group} gives
$H_1(p)\cong\T$. Thus $H_1(p)$ need not be trivial in a simple theory,
answering \cite[Question~4.9]{DKL} negatively.
\end{remark}

\begin{proof}[Proof of Theorem~\ref{thm:main}]
By Propositions~\ref{prop:mc} and~\ref{prop:simple}, $T$ is complete,
simple and $1$-based. Let $e\in\acl^{\mathrm{eq}}(\varnothing)$ and let
$O\coloneqq\{\sigma e:\sigma\in\Aut(\C)\}$ be its finite $\Aut(\C)$-orbit.
Choose a finite $\varnothing$-definable set $D\subseteq\C^{\mathrm{eq}}$
containing $e$. Then $O\subseteq D$, and $D\subseteq M^{\mathrm{eq}}$
for every small $M\preccurlyeq\C$ by elementarity. Hence
$\Aut(\C/M)$ fixes $O$ pointwise, and so does $\Autf_L(\C)$.
Thus the action on $O$ induces a homomorphism
$\pi\colon\Gal_L(T)\to\operatorname{Sym}(O)$ given by
$\pi(\sigma\Autf_L(\C))\coloneqq\sigma|_O$.
By Proposition~\ref{prop:group}, the group $\Gal_L(T)$ is divisible.
Put $m\coloneqq|\operatorname{Sym}(O)|$. For every $g\in\Gal_L(T)$
there is $h\in\Gal_L(T)$ with $g=h^m$, so
$\pi(g)=\pi(h)^m=\mathrm{id}_O$ by Lagrange's theorem.
Thus every automorphism of $\C$ fixes $e$, so
$\acl^{\mathrm{eq}}(\varnothing)=\operatorname{dcl}^{\mathrm{eq}}(\varnothing)$.

Put $E\coloneqq\{(a,b)\in\C^2:t(a)=t(b)\}$. For $a,b\in\C$,
\[
 E(a,b)\quad\Longleftrightarrow\quad
 \bigwedge_{n<\omega}\bigvee_{i=0}^{60}R_{n,i}(a,b).
\]
Indeed, suppose $t(a)=t(b)$ and fix $n<\omega$. Let $i<q_n$ be the
unique index with $\C\models R_{n,i}(a,b)$. By Definition~\ref{def:class}\eqref{eq:colour},
$i/q_n=U_n(a,b)=s_n(a,b)/q_n$ in $\T$. Since $s_n(a,b)\in[0,60]$
and $60<q_n$, both fractions lie in $[0,1)$ and hence are equal in $\R$.
Thus $i=s_n(a,b)\le60$. Conversely, if the partial type on the right
holds, then $U_n(a,b)$ has a representative in $[0,60/q_n]$ for every
$n<\omega$. Hence $t(b)-t(a)=\lim_{n\to\infty}U_n(a,b)=0$ by
Lemma~\ref{lem:basic}\ref{item:unique}.

By definition of $E$, $\bar t(a_E)\coloneqq t(a)$ defines an
injection $\bar t\colon\C/E\to\T$. Since $E$ is type-definable over
$\varnothing$, for every $\sigma\in\Aut(\C)$ and $a\in\C$ we have
$\sigma(a_E)=(\sigma a)_E$. Thus
$\bar t(\sigma(a_E))=t(\sigma a)=\bar t(a_E)+\rho(\sigma)$.
Fix $a\in\C$. For any $u\in\T$, Proposition~\ref{prop:group} gives
$\sigma\in\Aut(\C)$ with $\rho(\sigma)=u-t(a)$, so $\bar t(\sigma(a_E))=u$.
Hence $\bar t$ is a bijection under which the permutations induced by
$\Aut(\C)$ are precisely the translations of $\T$. In particular,
$|\C/E|=2^{\aleph_0}$, so $E$ is bounded.

Let $a\in\C$ be arbitrary. Choose $u\in\T\setminus\{0\}$ and, by
Proposition~\ref{prop:group}, $\sigma\in\Aut(\C)$ with $\rho(\sigma)=u$.
Since $\sigma$ fixes
$\acl^{\mathrm{eq}}(\varnothing)=\operatorname{dcl}^{\mathrm{eq}}(\varnothing)$
pointwise, $a$ and $\sigma a$ have the same strong type over $\varnothing$.
As $t(\sigma a)=t(a)+u\ne t(a)$, we have $\sigma(a_E)\ne a_E$.
Every $\tau\in\Autf_L(\C)=\ker\rho$ satisfies $t(\tau a)=t(a)$,
so no such $\tau$ sends $a$ to $\sigma a$. Thus $a$ and $\sigma a$
have distinct Lascar strong types over $\varnothing$.

Suppose that $a_E$ is interdefinable with a small sequence $d$ of
ordinary imaginaries. Fix a coordinate $e$ of $d$. Every automorphism
fixing $a_E$ fixes $e$, so $\tau(a_E)\mapsto\tau(e)$, for $\tau\in\Aut(\C)$,
defines a surjection from the orbit of $a_E$ onto the orbit of $e$.
Hence $e$ has at most $2^{\aleph_0}$ conjugates, so
$e\in\acl^{\mathrm{eq}}(\varnothing)$. Since this holds for every
coordinate of $d$, the automorphism $\sigma$ chosen above with
$\rho(\sigma)=u\ne 0$ fixes $d$ pointwise but moves $a_E$,
contradicting $\Aut(\C/d)=\Aut(\C/a_E)$.
\end{proof}

\section*{Acknowledgements}

Over the course of several months, the author investigated whether
Hrushovski's approach for simple Robinson theories could be adapted
to classical first-order logic. He restricted attention to the circle
group $\T$ and worked in essentially the same setting as in the present
paper. With the help of various AI models, starting with GPT-5.6, he
gradually narrowed down the combinatorial conditions and numerical bounds
needed for the construction to go through. The final combinatorial step
was obtained using GPT-6.3. The author then streamlined the circle construction and
reworked the extension argument in terms of shortest paths, in part
with further AI assistance.

Chernikov was partially supported by the NSF Research Grants DMS-2246598, DMS-2554164 and by the Alexander von Humboldt Foundation.

\end{document}